\documentclass[12pt]{amsart}
\usepackage{amscd}
\usepackage{amsmath}
\usepackage{cite}
\usepackage{amsxtra}
\usepackage{amsfonts}
\usepackage{amssymb}
\usepackage{color}
\usepackage[colorlinks=true,
            linkcolor=blue,
            citecolor=blue,
            urlcolor=blue,
            linktoc=all]{hyperref}

\newtheorem{theo}{Theorem}[section]
\newtheorem{coro}[theo]{Corollary}
\newtheorem{lem}[theo]{Lemma}
\newtheorem{prop}[theo]{Proposition}

\newtheorem{conj}[theo]{Conjecture}
\theoremstyle{definition}
\newtheorem{defi}[theo]{Definition}
\newtheorem{remark}[theo]{Remark}

\newtheorem{example}[theo]{Example}
\theoremstyle{remark}

\renewcommand{\theclaim}{\textup{\theclaim}}

\numberwithin{equation}{section}

\def\openone

{\mathchoice

{\hbox{\upshape \small1\kern-3.3pt\normalsize1}}

{\hbox{\upshape \small1\kern-3.3pt\normalsize1}}

{\hbox{\upshape \tiny1\kern-2.3pt\SMALL1}}

{\hbox{\upshape \Tiny1\kern-2pt\tiny1}}}

\makeatletter

\newbox\ipbox

\newcommand{\diracb}[1]{\left\langle #1\mathrel{\mathchoice

{\setbox\ipbox=\hbox{$\displaystyle \left\langle\mathstrut
#1\right.$}

\vrule height\ht\ipbox width0.25pt depth\dp\ipbox}

{\setbox\ipbox=\hbox{$\textstyle \left\langle\mathstrut
#1\right.$}

\vrule height\ht\ipbox width0.25pt depth\dp\ipbox}

{\setbox\ipbox=\hbox{$\scriptstyle \left\langle\mathstrut
#1\right.$}

\vrule height\ht\ipbox width0.25pt depth\dp\ipbox}

{\setbox\ipbox=\hbox{$\scriptscriptstyle \left\langle\mathstrut
#1\right.$}

\vrule height\ht\ipbox width0.25pt depth\dp\ipbox}

}\right. }

\newcommand{\dirack}[1]{\left. \mathrel{\mathchoice

{\setbox\ipbox=\hbox{$\displaystyle \left.\mathstrut
#1\right\rangle$}

\vrule height\ht\ipbox width0.25pt depth\dp\ipbox}

{\setbox\ipbox=\hbox{$\textstyle \left.\mathstrut
#1\right\rangle$}

\vrule height\ht\ipbox width0.25pt depth\dp\ipbox}

{\setbox\ipbox=\hbox{$\scriptstyle \left.\mathstrut
#1\right\rangle$}

\vrule height\ht\ipbox width0.25pt depth\dp\ipbox}

{\setbox\ipbox=\hbox{$\scriptscriptstyle \left.\mathstrut
#1\right\rangle$}

\vrule height\ht\ipbox width0.25pt depth\dp\ipbox}

} #1\right\rangle}

\newcommand{\beq}{\begin{equation}}
\newcommand{\eeq}{\end{equation}}

\newcommand{\eproof}{\hfill$\square$}
\def\blfootnote{\xdef\@thefnmark{}\@footnotetext}

\renewcommand{\mod}{\operatorname{mod}}

\input xy
\xyoption{all}
\usepackage{amssymb}

\def\R{\mathbb{R}}

\def\A{\mathcal{A}}

\def\Q{\mathbb{Q}}

\def\-{^{-1}}

\def\D{\mathcal{D}}

\def\C{\mathbb{C}}
\def\Z{\mathbb{Z}}
\def\A{\mathcal{A}}

\begin{document}

\title[On self-affine spectral measures]{On self-affine spectral measures}

\author{Lixiang An}

\address{School of Mathematics and Statistics and Hubei Key Laboratory of Mathematical Sciences, Central China Normal University, Wuhan 430079, P.R. China}

\email{anlixianghai@163.com}

\author{Rancheng Liu$^\ast$}

\address{School of Mathematics and Statistics and Hubei Key Laboratory of Mathematical Sciences, Central China Normal University, Wuhan 430079, P.R. China}

\email{liurancheng2023@163.com}

\author{Saidi Wei}

\address{School of Mathematics and Statistics, Pingdingshan University, Pingdingshan 467000, P. R. China}

\email{saidiwei2002@126.com}

\thanks{The research of Lixiang An and  Rancheng Liu is supported by NSFC grant 12171181 and 11971194.} 
\thanks{$\ast$ Corresponding author.}

\maketitle

\begin{abstract}
A probability measure $\mu$ on $\R^n$ is called a spectral
measure if $L^2(\mu)$ admits an exponential orthonormal basis.
Let $A\in M_n(\R)$ be an expanding matrix and
$\D\subset\R^n$ be a finite set with $\#\D\geq2$.
We investigate the spectrality of the associated
self-affine measure
$$
\mu_{A,\D}
=\delta_{A^{-1}\D}\ast\delta_{A^{-2}\D}\ast\cdots
=\mu_k\ast\mu_{>k},
$$
where $\mu_k$ is the convolution product of the first $k$
discrete measures. We prove that every spectrum of
$\mu_{A,\D}$ induces a weighted Fourier Parseval frame
for $L^2(\mu_k)$ for each $k\geq1$.
This finite-level completeness principle enables us to
establish arithmetic rigidity for one-dimensional
self-similar spectral measures: if the zero set of
$\widehat{\delta}_{\D}$ is contained in a finite union
of lattices, then spectrality forces $A\in\Z$ and $\D\subset\Z$ up to translation and scaling.
Furthermore, all spectra containing the origin lie in
a common lattice depending
only on the measure. These results provide a partial
resolution of the long-standing \L aba-Wang conjecture.
\end{abstract}

\tableofcontents

\section{Introduction}

\subsection{Spectral measures}
Let $\mu$ be a Borel probability measure with compact support on $\R^{n}$ and let $e_t$ denote the exponential function $e_t(x)=e^{2\pi i \langle t,x\rangle}$ $(t,x\in \R^{n})$.
We say that $\mu$ is a {\it spectral measure} if there exists a sequence of exponential functions 
$$E(\Lambda): = \{e_{\lambda}(x):\lambda\in\Lambda\}$$ forms an orthonormal basis of $L^2(\mu)$. In this case,  $\Lambda$ is called a {\it spectrum} for $\mu$. 
The existence and structure of spectra are basic problems in harmonic analysis, originating in the seminal work of Fuglede \cite{F1974}.

A spectral measure is necessarily of pure type: it is either purely discrete, or purely absolutely continuous or purely singular continuous with respect to Lebesgue measure \cite{HLL2013}.   
It was shown in \cite{DL2014-1} that an absolutely continuous spectral measure must be  the normalized Lebesgue measure supported on a measurable set $\Omega$ with finite positive measure. Hence, classifying absolutely continuous spectral measure reduced to the famous Fuglede's conjecture \cite{F1974} which asserts that ${\bf 1}_\Omega dx$ is a spectral measure if and only if $\Omega$ is a translational tile.  Although Fuglede's conjecture is false in general \cite{Z2026,T2004,KM2006-1}, it has been established for convex domains in all dimensions \cite{LM2022}. In dimension one, the conjecture remains an important open problem.
 
In the purely discrete case, it is not difficult to show that a discrete spectral probability measure has only finitely many atoms and all atoms are of equal weight, i.e. $\mu = \delta_{\D} = \frac1{\#\D} \sum_{d\in\D}\delta_d$ where $\delta_d$ is the Dirac measure at $d$. These cases are not only interesting on their own, but they also have connections to the absolutely continuous case. In the disproof of the $5$-dimensional case, Tao \cite{T2004} constructed a counterexample to  Fuglede's conjecture in finite groups $\Z^5_3$, which immediately leads to a counterexample in the classical Fuglede's conjecture. The study of spectral sets in finite abelian groups has also played an important role in understanding Fuglede's conjecture; see \cite{M2022} and the references therein.

A major development was the discovery by Jorgensen and Pedersen
\cite{JP1998} that the middle-fourth Cantor measure
$\mu_{4,\{0,2\}}$ is spectral. One of its spectra is
\[
\Lambda=
\left\{
\sum_{k=0}^{n-1}4^k\ell_k:
n\geq 1,\,\,
\ell_k\in\{0,1\}
\right\}.
\]
This opened a new direction in the study of Fourier bases on fractals.
A surprising and interesting phenomenon, which was found by Strichartz in \cite{S2000,S2006}, is that the Mock Fourier series  corresponding to the spectrum $\Lambda$ can have much better convergence properties than
their classical counterparts on the unit interval: Fourier series of continuous functions converge uniformly and Fourier series of $L^p$-functions converge in the $L^p$-norm for $1\le p <\infty$. 
Subsequent work has developed constructions and characterizations of
spectra for fractal measures; see, for instance, \cite{AFL2019,AH2014,
AHL2023, AL2023,D2012,DC2021,DHL2014,DHL2013,DHL2019,DL2017}.
Nevertheless, a general characterization of fractal spectral measures remains out of reach.
The main focus of this paper is fractal measures induced by self-affine iterated function systems.  

\subsection{Self-affine spectral measures} Let $A$ be an expanding matrix on $\R^{n}$ (i.e., all eigenvalues have
modulus strictly greater than 1), $\D\subset \R^{n}$ be a finite set with $m:=\#\D$ ($\#$ denotes the cardinality) and ${\bf p}  = (p_d)_{d\in\D}$ be a positive probability vector.  Then the {\it self-affine iterated function system} (IFS) $\{\phi_d(x)=A^{-1}(x+d)\}_{ d\in \D}$ arises a natural {\it self-affine measure} $\mu:=\mu_{A, \D, {\bf p}}$  satisfying that
\begin{equation*}\label{eq.0}
\mu(E)=\sum_{d\in \D}p_d\mu\big(\phi_d^{-1}(E)\big)
\end{equation*}
for every Borel set $E$, see Hutchinson \cite{H1981}. This measure is supported on the self-affine set $T(A, \D)$,  which is the unique nonempty compact set satisfying that
$$T(A, \D)=\bigcup_{d\in \D}\phi_d\big(T(A, \D)\big).$$   
If $A^{-1}=\rho O$, where $0<\rho<1$ and $O$ is
an orthogonal matrix, then the associated measure
is called a self-similar measure. When the weights are equal, we write $\mu_{A,\D}$ for
$\mu_{A,\D,\mathbf p}$. Deng and Chen proved that spectral
self-affine measures have equal weights \cite{DC2021}. Accordingly, the spectral measures considered in
our main results will be taken with equal weights.

To the best of our knowledge, most constructions of self-affine spectral measures have been based on the  idea of Hadamard triple.
Let $A\in M_{n}(\Z)$ be an expanding matrix and let $\D,  {\mathcal L}\subset\Z^{n}$ be finite sets with $\#{\mathcal L}=\#\D=m$. The triple $(A, \D, {\mathcal L})$ is called a {\it Hadamard triple} if the matrix
$$\frac{1}{\sqrt{m}}\left[e^{-2\pi i \langle A^{-1}d, \ell\rangle}\right]_{d\in \D, \ell\in {\mathcal L}}$$
is unitary. The key reason for these self-affine measures to be spectral is that $\mu_{A,\D}$ is an infinite convolution of discrete measures
 \begin{eqnarray*}\label{decom}
 \mu_{A,\D} &=& \delta_{A^{-1}\D}\ast\delta_{A^{-2}\D}\ast\delta_{A^{-3}\D}\ast\cdots\\
 &=&\mu_k\ast\mu_{>k},
 \end{eqnarray*}
where $\mu_k$ is the convolutional product of the first $k$ discrete measures and $\mu_{>k}(\cdot)=\mu_{A, \D}(A^{k}\cdot)$ by self-similarity.
For each $k\ge 1$, we set
$$\D_k:=\D+A\D+\cdots+A^{k-1}\D=\left\{\sum_{j=0}^{k-1}A^jd_j: d_j\in\D\right\},$$
and
$${\mathcal L}_k:={\mathcal L}+A^{T}{\mathcal L}+\cdots+(A^{T})^{k-1}{\mathcal L}=\left\{\sum_{j=0}^{k-1}(A^{T})^j\ell_j: \ell_j\in {\mathcal L}\right\}.$$
Note that if $(A, \D, {\mathcal L})$ is a Hadamard triple, then each $\mu_k$ is a spectral measure with a spectrum ${\mathcal L}_k$ for $k\geq1$. A much deeper result, established by {\L}aba and Wang \cite{LW2002} in dimension one and by Dutkay,
Haussermann and Lai \cite{DHL2019} in arbitrary dimensions, asserts that the weak limit $\mu_{A, \D}$ is spectral. However, the Hadamard-triple condition is not necessary for spectrality \cite{FHL2015}. Even in dimension one, the characterization of
self-similar spectral measures is far from complete, while in higher dimensions, most characterization
results are restricted to rather special classes of expanding matrices and digit sets. This motivates us
to consider the following natural converse question.

\bigskip
{\bf (Qu)}: If $\mu_{A, \D}$ is a spectral measure, must $\mu_k$ be a spectral measure for every $k\geq1$?

\bigskip

In dimension one, a related question was considered
by {\L}aba and Wang \cite{LW2002} in their study of
Cantor spectral measures. Motivated by this question,
we establish a finite-level completeness principle
for self-affine spectral measures in arbitrary dimensions.
Rather than establishing the spectrality of $\mu_k$
directly, we show that the finite convolution factors
inherit a weaker, yet highly restrictive, form of
spectral completeness.

\bigskip

\subsection{Main results} Before stating our main results, we introduce some notation.  For a compactly supported Borel probability measure $\mu$, we write
\begin{equation*}\label{eq.1}
\widehat\mu(\xi):=\int_{\R^n}e_{\xi}(-x)\,\mathrm{d}\mu(x),\quad
\mathcal Z(\widehat\mu):=\{\xi\in\R^n:\ \widehat\mu(\xi)=0\}.
\end{equation*}
It is easily verified that $E(\Lambda)$ is an orthonormal set of $L^{2}(\mu)$ if and only if
\begin{equation*}\label{bi-zero}
(\Lambda-\Lambda)\backslash\{0\}\subset \mathcal{Z}\big(\widehat{\mu}\big).
\end{equation*}
Clearly, if $E(\Lambda)$ is an orthonormal set, then so is $E(\Lambda-a)$ for any $a\in\R^{n}$. Throughout the paper, we use the notation $\Lambda$ to denote a set such that $0\in\Lambda$. 

We also recall the notion of a weighted Fourier frame.
A family $\{a_{\lambda} e_{\lambda}(x): \lambda\in\Lambda\}$ where $\{a_{\lambda}\}_{\lambda\in\Lambda}$ are complex numbers,  is called a {\it weighted Fourier frame} for $L^2(\mu)$ if  there exist constants $0<C_1\le C_2<\infty$ such that 
$$C_1\|f\|^2\le \sum_{\lambda\in\Lambda}\left|\int f(x)\cdot a_{\lambda}e_{\lambda}(-x)d\mu(x)\right|^2\le C_2\|f\|^2, \quad \forall f\in L^2(\mu).$$
It is called a {\it weighted Fourier Parseval frame} if $C_1=C_2=1$. Unlike an orthonormal basis, a Parseval
frame may be redundant, but it retains the exact norm identity that expresses completeness. 
The early systematic study of weighted Fourier frames for fractal measures was carried out by Dutkay, Han and Weber \cite{DHW2014}. This was followed by in-depth work of Picioroaga and Weber \cite{PW2017} and of Dutkay and Ranasinghe \cite{DR2018} on self-affine measures. For background on frame theory, we refer the reader to \cite{C2016}. 

For a spectrum $\Lambda$ of $\mu_{A,\D}$ with $0\in \Lambda$, define
\begin{equation*}\label{eq-Lam-n}
\Lambda_{k}:=\{\lambda\in\Lambda:\widehat{\mu}_{A,\D}((A^{T})^{-k}\lambda)\neq0\}.
\end{equation*}
Our first main result is the following.

\medskip
\begin{theo}\label{complete1}
Let $A\in M_n(\R)$ be expanding and $\D\subset\R^n$ be a set with $\#\D=m\geq2$. Suppose that $\mu_{A,\D}$ admits a spectrum $\Lambda$ with $0\in \Lambda$. Then, for every $k\ge1$, 
\begin{enumerate}
\item $\Lambda_k\subset\mathcal Z(\widehat\mu_k)\cup\{0\}$;
\item the family
$$
\left\{\left|\widehat\mu_{A,\D}((A^T)^{-k}\lambda)\right|\cdot e_\lambda:\ \lambda\in\Lambda_k\right\}
$$
forms a weighted Fourier Parseval frame for $L^2(\mu_k)$.
\end{enumerate}
\end{theo}

\bigskip

According to Theorem \ref{complete1}, we will obtain the following immediate consequence. 

\bigskip

\begin{coro}\label{coro-finite-level-completeness}
Under the assumptions of Theorem \ref{complete1},
for every $k\ge1$,
\begin{equation*}
\operatorname{span}\left\{e_{\lambda}:
\lambda\in\Lambda\cap(\mathcal{Z}(\widehat{\mu}_k)\cup\{0\})\right\}=L^2(\mu_k).
\end{equation*}
\end{coro}

\bigskip
This finite-level completeness principle also provides
a new approach to the spectrality problem for
self-affine measures. Indeed, if for every orthogonal
set $\Lambda$ with $0\in\Lambda$, the structure of the
Fourier zero set forces $E(\Lambda_k)$ to lie in a
proper subspace of $L^2(\mu_k)$ for some $k\geq1$,
then $\mu_{A,\D}$ cannot be spectral. This provides
a finite-dimensional obstruction to spectrality
without requiring a direct analysis of the
Jorgensen--Pedersen identity
$$
\sum_{\lambda\in\Lambda}
|\widehat\mu_{A,\D}(\xi+\lambda)|^2=1,
\quad \xi\in\R^n.
$$
Further applications and examples illustrating
Theorem~\ref{complete1} are presented in Section~4.

We next apply Theorem \ref{complete1} to study the $\L$aba-Wang conjecture. Let $A=[1/\rho]$ with $0<\rho<1$ and let $\D\subset\R$ be a finite digit set. We may also assume, without loss of
generality, that $0\in\D$. In this setting, we adopt the notation
$$
\mu_{\rho,\D,{\bf p}}:=\mu_{1/\rho,\D,{\bf p}}
$$
for the corresponding self-similar measure.

\bigskip
\begin{conj}[{\L}aba-Wang conjecture]
Let $0<\rho<1$  and $0\in\D\subset\R$ be a set with $m:=\#\D\geq2$. If $\mu_{\rho,\D,{\bf p}}$ is a spectral measure, then
\begin{enumerate}
\item ${\bf p}$ is an equal-weight probability vector, i.e. $p_j = 1/m.$
\item $1/\rho=b$ for some integer $b\geq2$.
\item There exists $\alpha\neq0$ such that $\alpha\D =  {\mathcal C}$ where ${\mathcal C}\subset \Z$ and ${\mathcal C}$ tiles $\Z_b$, i.e. there exists $\A$ such that ${\mathcal C}\oplus\A\equiv \Z_b  (\mod{ b})$.
\end{enumerate}
\end{conj}

The above direct sum means that $c+a$ are all distinct elements for all $c\in{\mathcal C}$ and $a\in\A$ and they form a complete residue classes modulo $b$. The equal-weight assertion has been established by Deng and Chen \cite{DC2021}. Concerning the contraction ratio, An and Wang \cite{AW2021} proved a satisfactory result under the assumption that ${\mathcal Z}(\widehat{\delta}_{\D})$ is contained in a single lattice and Lu\cite{L2026-2} proved it under the assumption $\D\subset\Z$. These results were attributed to  a series of earlier studies of the spectrality of the Bernoulli convolution and $N$-Bernoulli measures by Dai, He, Hu and Lau \cite{HL2008,D2012,DHL2014}.

The description of the digit set were much more delicate to deal with since it is related to Fuglede’s conjecture
on cyclic groups. Condition (iii)
is unfortunately not the correct condition to state either. To avoid relating the problem to Fuglede’s conjecture, An and Lai \cite{AL2023} proposed a modified conjecture in terms of product-form Hadamard triples. Important classification results have also been obtained for digit sets of small cardinality; see \cite{AHL2023} for the cases $\#\D\le 4$.

In this paper, we focus on the arithmetic restrictions on the digit set and on the corresponding
structure of the spectra. We introduce a condition on the zero set of the digit mask. For a finite
set $\D\subset\R$, let 
$$M_{\D}(\xi):=\widehat{\delta}_{\D}(\xi)=\frac1m\sum_{d\in\D}e_{d}(-\xi).$$
We say that $\D$ satisfies the {\it finite-lattice-zero condition}, abbreviated as (FLZ),  if there exist finitely many nonzero real numbers $\alpha_1, \alpha_2, \cdots, \alpha_N$ such that 
$${\mathcal Z}(M_{\D})\subset\bigcup_{k=1}^N\alpha_k\Z.$$
Condition (FLZ) extends the single-lattice hypothesis used by An and Wang \cite{AW2021}. Our second main result is the following.

\medskip
\begin{theo}\label{main-theorem}Let $0<\rho<1$ and let $0\in\D\subset\R$ be a finite set with $\#\D\geq2$ satisfying the (FLZ). If  $\mu_{\rho,\D}$ is a spectral measure, then 
\begin{enumerate}
\item $1/\rho$ is an integer.
\item There exists $\alpha\neq 0$ such that $\alpha \D \subset\Z$.
\item There exists an integer $\kappa\geq1$ such that for every spectrum $\Lambda$ of $\mu_{\rho,\D}$ with $0\in\Lambda$, $$\Lambda\subset\frac{\alpha}{\kappa}\Z.$$ 
\end{enumerate}
\end{theo}

\medskip
\begin{remark}
    While the present manuscript was under final revision,  Jinjun Li\cite{L2026-1} independently proved that assertions (i) and (ii) of the above theorem hold for self-similar spectral measures without the (FLZ) assumption. Our approach is independent
of his work and is based on the finite-level completeness
principle established in Theorem \ref{complete1}.
This principle also enables us to obtain the common
lattice property of spectra in
Theorem~\ref{main-theorem} (iii), which is not covered
by his results.
\end{remark}

\bigskip
We conclude the introduction by outlining the proof. In Section 2, we establish the weighted Parseval frame principle in Theorem \ref{complete1}. Section 3 is devoted to the proof of Theorem \ref{main-theorem}. The proof proceeds  as follows and readers can refer to the relevant subsections for the detailed proofs:  
\begin{enumerate}
\item[(1)] In Subsection 3.1, we will show that $\mu_{\rho,\D}$ cannot
be spectral if $\rho^r\notin\Q$ for every integer $r\ge1$ (Theorem \ref{irrational}). The key observation is that  the finite-level completeness condition in Theorem \ref{complete1} cannot
be satisfied in this case.
\item[(2)] In Subsection 3.2, we consider the case $\rho^r\in\Q$
for some integer $r\geq1$. By analyzing the zero set of $\widehat{\mu}_{\rho,\D}$, we prove that every spectrum $0\in \Lambda$ of $\mu_{\rho,\D}$ must be contained in $\beta\Q$ for some nonzero real number $\beta$ (Proposition \ref{prop-lattice}).
\item [(3)]In Subsection 3.3, we will complete the proof of Theorem \ref{main-theorem}. Following the rational equivalence class decomposition introduced by Lagarias and Wang \cite{LW1996}, we investigate the arithmetic structure of the digit set $\D_r$. By exploiting the completeness of the corresponding weighted Fourier Parseval frames, we show that $\D_r$ is contained in $\Z$ after a suitable scaling (Theorem \ref{th-lattice-spectrum}). Finally, combining this result with  the theorem of An and Wang \cite{AW2021}, we complete the proof of Theorem \ref{main-theorem}.
\end{enumerate}
Finally, Section 4 is devoted to
 examples and concluding remarks of Theorem \ref{complete1}.

\bigskip

\section{From Spectra to  weighted frame spectra}
In this section, we show that a spectrum of a self-affine measure induces a weighted Fourier
Parseval frame for each of its finite-level convolution measures. The main ingredient is the weak
no-overlap property, which allows us to identify $L^2(\mu_k)$ with a subspace of $L^2(\mu_{A,\D})$ through an isometric operator.
Throughout this section, we denote $\mu=\mu_{A, \D}$.

\subsection{The weak no-overlap condition}
This subsection is devoted to the study of the weak no-overlap condition from a fractal
geometry point of view. It was first introduced by Deng and Chen \cite{DC2021}. Note that no spectral measure assumption is imposed.  

We first introduce notation to describe our IFS. 
Let $A$ be an expanding matrix and let $\D\subset\R^{n}$ be a finite vector set with $0\in\D$ and $m:=\#\D\geq2$. Consider the iterated function system 
\begin{equation*}\label{def-IFS}
\phi_d(x) = A^{-1}(x+d),\quad d\in\D, x\in\R^{n},
\end{equation*}
and denote its attractor by $T=T(A, \D)$. For each integer $k\ge1$, let 
$\D^k:=\D\times\D\times\cdots\times\D$ be the $k-$copies of $\D$. 
For each ${\bf d}=(d_1, d_2, \cdots, d_k)\in\D^k$, set
$$a_{\bf d}=\sum_{j=1}^{k}A^{k-j}d_{j}\in\D_k,\quad \phi_{\bf d}=\phi_{d_1}\circ \phi_{d_2}\circ\cdots\circ \phi_{d_k}.$$
Then
\begin{equation*}
\phi_{{\bf d}}(x)= A^{-k}\left(x+a_{\bf d}\right).
\end{equation*}
Also for any set $E\subset\R^{n}$, we define $E_{\bf d}:=\phi_{\bf d}(E)$. For the equal weight probability vector ${\bf p}=(1/m, 1/m\cdots, 1/m)$, the associated self-affine measure $\mu=\mu_{A, \D}$ is the unique Borel probability measure supported on $T$ which satisfies the invariance identity 
\begin{equation}\label{eqmu}
\mu = \frac1m\sum_{d\in\D}\nu_{d},
\end{equation}
where $\nu_{d}$ is defined by $\nu_d(E):=\mu(\phi_d^{-1}(E))$ for each Borel set $E$, see \cite{H1981}. Iterating this identity yields
\begin{eqnarray}\label{Tunion}
\mu=\frac1{m^k}\sum_{{\bf d}\in\D^k}\nu_{\bf d},
\end{eqnarray}
where $\nu_{\bf d}(E)=\mu(\phi_{\bf d}^{-1}(E))$ for all Borel sets $E$.

\bigskip

\begin{defi}
We say that  $\mu$ satisfies the {\it weak no-overlap condition} if there exists a Borel subset $\widetilde{T}\subset T$ such that $\mu(\widetilde{T})=1, \widetilde{T}=\bigcup_{d\in\D}\widetilde{T}_d$ and $\mu(\widetilde{T}_d\cap \widetilde{T}_d')=0$ for any $d\neq d'\in\D$.
\end{defi}

\bigskip
The following lemma extends the first-level no-overlap property to every level. It also shows that distinct words give distinct digit expansions, so that $\mu_k$ is the uniform measure on its support.

\begin{lem}\label{wov}
Suppose that $\mu$ satisfies the weak no-overlap condition with a full-measure Borel set $\widetilde{T}$. Then, for each $k\geq1$,  the following assertions hold:
\begin{enumerate}
\item The sets ${\widetilde T}_{\mathbf d}$, $\mathbf d\in\D^k$,
cover $\widetilde T$ and are pairwise disjoint up to
$\mu$-null sets. Moreover,
\begin{equation*}\label{eq-cylinder-mass}
\mu({\widetilde T}_{\mathbf d})=\frac1{m^{k}}.
\end{equation*}
\item For any $\mathbf d,\mathbf d'\in\D^k$,
\begin{equation*}\label{eq-nu2}
\nu_{\mathbf d'}({\widetilde T}_{\mathbf d})
=\begin{cases}
1,&\mathbf d'=\mathbf d,\\
0,&\mathbf d'\ne\mathbf d.
\end{cases}
\end{equation*}
\item The $m^k$ expansions in $\D_k$ are distinct. In particular,
\begin{equation*}\label{eq-mun-uniform}
\#\D_k=m^k,
\quad
\mu_k=\frac1{m^k}\sum_{a\in\D_k}\delta_{A^{-k} a}.
\end{equation*}
\end{enumerate}
\end{lem}

\begin{proof} Since
$\mu=1/m\sum_{d\in\D}\nu_{d}$, we have
$\nu_{d}\ll\mu$ for every ${d}\in\D$. Also,
$\nu_{d}({\widetilde T}_{d})=1$. It follows from the weak no-overlap
condition that, for distinct $d,d'\in\D$, 
$$
\nu_{d'}({\widetilde T}_d)
=\nu_{d'}({\widetilde T}_d\cap {\widetilde T}_{d'})=0.
$$
Consequently, for every Borel set
$B\subset\widetilde T$,
\begin{equation}\label{eq-cylinder-scaling}
\mu(\phi_d(B))
=\frac1m\nu_d(\phi_d(B))
=\frac1m\mu(B),
\end{equation}
where the last equality follows from the injectivity of
$\phi_d$. Since every $\phi_d(\widetilde T)$ is
contained in $\widetilde T$, iterating
\eqref{eq-cylinder-scaling} yields
\begin{equation}\label{eq-word-scaling}
\mu(\phi_{\mathbf d}(B))
=\frac1{m^{k}}\mu(B),
\quad B\subset\widetilde T.
\end{equation}
Taking $B=\widetilde T$ in
\eqref{eq-word-scaling} gives
$\mu({\widetilde T}_{\mathbf d})=1/m^{k}$.

The identity
$\widetilde T=\bigcup_{\mathbf d\in\D^k}{\widetilde T}_{\mathbf d}$ follows by iterating the defining invariance relation. 
We next prove by induction on $k$ that all $k$-level cylinders $\widetilde{T}_{\bf d}$ are pairwise
disjoint up to $\mu$-null sets. For $k=1$, the conclusion follows directly from the weak
no-overlap condition.  Now suppose that the conclusion holds  for some $k\geq 1$. For any ${\bf d}\in\D^k$, the invariance identity  gives
\[
\widetilde{T}_{\bf d}
=\bigcup_{d_{k+1}\in\D}
\widetilde{T}_{({\bf d}, d_{k+1})}.
\]
Thus, the $(k+1)$-level cylinders are contained in the
$k$-level cylinders.  If two words ${\bf d}_{k+1}, {\bf d}_{k+1}'\in\D^{k+1}$ have different prefixes
of length $k$, their corresponding cylinders have
intersection of $\mu$-measure zero by the induction
hypothesis. If they have the same prefix ${\bf d}_{k}$
but different last digits ${d_{k+1}},{d_{k+1}'}\in\D$, then by \eqref{eq-word-scaling}
\[
\begin{aligned}
\mu\big(\widetilde{T}_{{\bf d}_{k+1}}\cap \widetilde{T}_{{\bf d}_{k+1}'}\big)&=\mu\big(\phi_{{\bf d}_k}(\widetilde{T}_{d_{k+1}}\cap \widetilde{T}_{d_{k+1}'})\big)\\
&=\frac{1}{m^k}\mu(\widetilde{T}_{d_{k+1}}\cap \widetilde{T}_{d_{k+1}'})=0,
\end{aligned}
\]
where the last line follows from the induction
hypothesis on $k=1$. Consequently, all $(k+1)$-level cylinders $\widetilde{T}_{\bf d}$ are pairwise
disjoint up to $\mu$-null sets. Thus (i) follows.

For all ${\bf d}\in\D^k$,
\begin{equation}\label{eq-nu0}
    \nu_{\bf d}(\widetilde{T}_{\bf d})=\mu(\widetilde{T})=1.
\end{equation}
Since $\nu_{\mathbf d}$
is concentrated on $\widetilde{T}_{\mathbf d}$, the pairwise
$\mu$-null intersections established above give
$\nu_{\mathbf d'}(\widetilde{T}_{\mathbf d})=0$ whenever
$\mathbf d'\ne\mathbf d$. Thus (ii) follows.

\medskip
Finally, if two distinct words $\mathbf d,\mathbf d'$
had $a_{\mathbf d}=a_{\mathbf d'}$, then
it would imply
$\phi_{\mathbf d}=\phi_{\mathbf d'}$. Hence
$\nu_{\mathbf d}=\nu_{\mathbf d'}$, contradicting
(ii). Therefore all $m^k$ expansions
are distinct, and \eqref{eq-mun-uniform} follows.
\end{proof}

\bigskip
Suppose that the weak no-overlap condition is satisfied, according to Lemma \ref{wov}, there is a natural one-to-one correspondence between $\D^k$ and $\D_k$,
by identifying ${\bf d}:=(d_1, d_2, \cdots, d_{k})$ and $a_{\bf d}=\sum_{j=1}^{k}A^{k-j}d_j$. With an abuse of notation,
these two will be used interchangeably.  

\bigskip

\subsection{Fourier Parseval frames} We next construct an isometric embedding from $L^2(\mu_k)$ into $L^2(\mu)$. The construction is a standard consequence of a convolution inequality for $L^p$
spaces; see Dutkay, Han and Weber \cite[Proposition 2.7-2.8]{DHW2014}.

\bigskip
\begin{prop}\label{derivative} \cite{DHW2014}
Let $\mu=\nu\ast\eta$ be the convolution of two probability measures $\nu, \eta$ on $\mathbb R^{n}$. For $f\in L^1(\nu)$, the measure $(fd\nu)\ast\eta$ is absolutely continuous w.r.t. $\mu$. We denote by $P_{\nu,\eta}f$ the Radon-Nikodym derivative: 
$$P_{\nu,\eta}f=\frac{d((fd\nu)\ast\eta)}{d\mu}.$$
If  $f\in L^p(\nu)$ where $1\le p\le \infty$, then the function $P_{\nu,\eta}f$ is also in $L^p(\mu)$ and 
$$\|P_{\nu,\eta}f\|_{L^p(\mu)}\le \|f\|_{L^p(\nu)}.$$
\end{prop}

\bigskip
Applying Proposition \ref{derivative} to the convolution decomposition $\mu_{A,\D}=\mu_k\ast\mu_{>k}$,  we obtain the contraction $P_{k}:L^2(\mu_k)\longrightarrow L^2(\mu)$ defined by
\begin{equation}\label{operator}
P_{k}f=\frac{d((f\,d\mu_k)\ast \mu_{>k})}{d\mu}\quad\ \text{ for all } f\in L^2(\mu_k).  
\end{equation}
The Hilbert-adjoint operator  $P_{k}^*: L^2(\mu)\longrightarrow L^2(\mu_k)$ of $P_k$ is characterized by 
    $$\langle P_{k}f, g\rangle_{L^2(\mu)}=\langle f, P_{k}^*g\rangle_{L^2(\mu_k)},$$
for all $f\in L^2(\mu_k), g\in L^2(\mu)$. A priori, 
$P_k$   is only a bounded linear contraction. The weak no-overlap condition upgrades this contraction to an isometry.

\bigskip
\begin{prop}\label{prop-P}
Suppose that the self-affine measure $\mu$ satisfies the weak no-overlap condition with a full-measure Borel subset $\widetilde{T}$. Then for each $k\geq 1$,  $P_k$ is an isometry and 
$P_k^{*}P_{k}={\bf I}_{L^2(\mu_{k})}.$
\end{prop}

\begin{proof} Fix $k\geq1$ and a word ${\bf d}\in\D^k$. 
By the definition of $\nu_{\bf d}$ and
$\mu_{>k}$,
\begin{equation}\label{eq-cylinder-convolution}
\nu_{\mathbf d}
=\delta_{A^{-k} a_{\mathbf d}}\ast \mu_{>k}.
\end{equation}
By the weak no-overlap condition and Lemma \ref{wov} (ii), for any Borel set $B\subset\R^n$, 
\begin{align*}
\mu(B\cap \widetilde{T}_{\bf d})&=\frac1{m^k}\sum_{{\bf d}'\in\D^{k}}\nu_{{\bf d}'}(B\cap\widetilde{T}_{\bf d})\\
&=\frac1{m^k}\nu_{\bf d}(B\cap\widetilde{T}_{\bf d})\\
&=\frac1{m^k}\nu_{\bf d}(B).
\end{align*}
Therefore, the probability measure $\nu_{\bf d}$ is absolutely continuous with respect to  $\mu$ and  
the Radon-Nikodym derivative is 
\begin{equation}\label{eq-nu}
\frac{d\nu_{\bf d}}{d\mu}=m^k {\mathcal X}_{\widetilde{T}_{\bf d}},
\quad \mu\text{-a.e.}
\end{equation}
By Lemma \ref{wov} (iii), 
\[
\mu_k=\frac1{m^k}
\sum_{\mathbf d\in\D^k}
\delta_{A^{-k}a_{\mathbf d}}.
\]
Hence, for any $f\in L^{2}(\mu_{k})$,
\begin{equation*}\label{eq-f}
    (fd\mu_k)\ast\mu_{>k}=\frac1{m^k}\sum_{{\bf d}\in\D^{k}}f(A^{-k}a_{\bf d})\nu_{{\bf d}},
\end{equation*}
Combining this identity with \eqref{eq-cylinder-convolution} and \eqref{eq-nu} gives
\begin{eqnarray*}
P_kf&=&\frac{d\big((fd\mu_k)\ast\mu_{>k}\big)}{d\mu}=\sum_{{\bf d}\in\D^{k}}f(A^{-k}a_{\bf d}){\mathcal X}_{\widetilde{T}_{\bf d}},
\qquad \mu\text{-a.e.}
\end{eqnarray*}
By Lemma 2.2 (i), the cylinders $\widetilde{T}_{\mathbf d}$ are pairwise
disjoint up to $\mu$-null sets and each has measure
$1/m^{k}$, we conclude that
$$
\begin{aligned}
\|P_kf\|_{L^2(\mu)}^2
=\frac1{m^k}\sum_{\mathbf d\in\D^k}
|f(A^{-k}a_{\bf d})|^2=\|f\|_{L^2(\mu_k)}^2.
\end{aligned}
$$
Therefore, $P_k$ is an isometry, which implies
$P_k^*P_k={\bf I}_{L^2(\mu_k)}$.
\end{proof}

\bigskip
The preceding isometry is available whenever the weak no-overlap condition holds. The following 
result of Deng and Chen shows that this condition is automatic for spectral self-affine measures.

\bigskip
\begin{theo}\label{DC2021}\cite[Theorem 1.1]{DC2021}
    Suppose that a self-affine measure $\mu$ is spectral, then it satisfies the weak no-overlap condition.
\end{theo}

\bigskip
 We now prove Theorem \ref{complete1} from the introduction. Recall that 
 $$\Lambda_k:=\{\lambda\in\Lambda: \widehat{\mu}((A^T)^{-k}\lambda)\neq0\}.$$

\bigskip
{\bf Proof of Theorem \ref{complete1}.}
(i) As $0\in\Lambda$ and $E(\Lambda)$ is an orthogonal set in $L^2(\mu)$, we have,  
$$\widehat{\mu}(\lambda)=0,\quad \lambda\in\Lambda\setminus\{0\}.$$
By the convolution decomposition $\mu=\mu_k\ast\mu_{>k}$,
\begin{equation*}
\widehat{\mu}(\lambda)=\widehat{\mu}_k(\lambda)\widehat{\mu}((A^{T})^{-k}\lambda)=0.
\end{equation*}
Consequently, if $\lambda\in\Lambda_k\setminus\{0\}$, then the second factor is nonzero by the definition of $\Lambda_k$ and hence $\widehat{\mu}_k(\lambda)=0$. Since $0\in\Lambda_k$, this proves (i).

\bigskip
(ii) By Theorem \ref{DC2021}, the spectral
measure $\mu$ satisfies the weak no-overlap condition. Thus, Proposition \ref{prop-P} applies. For every $f\in L^2(\mu_k)$ and $\lambda\in\Lambda$, the definition \eqref{operator} of $P_k$ and the convolution identity give 

\begin{eqnarray*}
\langle P_kf, e_{\lambda}\rangle_{L^2(\mu)}
&=&\int e_{\lambda}(-x)d(fd\mu_{k}\ast\mu_{>k})(x)\\
&=& \left(\int e_{\lambda}(-y)f(y)d\mu_k(y)\right)\left(\int e_{\lambda}(-z)d\mu_{>k}(z)\right)\\
&=&\widehat{\mu}((A^T)^{-k}\lambda) \langle f, e_{\lambda}\rangle_{L^2(\mu_k)}.
\end{eqnarray*}
Since $E(\Lambda)$ is an orthonormal basis for $L^2(\mu)$, Parseval's identity and the isometry of $P_k$ imply
\begin{eqnarray*}
\|f\|^2_{L^2(\mu_k)}&=&\|P_kf\|^2_{L^2(\mu)}\\
&=&\sum_{\lambda\in\Lambda}\left|\langle P_kf, e_{\lambda}\rangle_{L^2(\mu)}\right|^2\\
&=&\sum_{\lambda\in\Lambda}\left|\widehat{\mu}((A^T)^{-k}\lambda) \langle f, e_{\lambda}\rangle_{L^2(\mu_k)}\right|^2\\
&=&\sum_{\lambda\in\Lambda_k}\left| \langle f, |\widehat{\mu}((A^T)^{-k}\lambda)| e_{\lambda}\rangle_{L^2(\mu_k)}\right|^2.
\end{eqnarray*}
Hence, $\{|\widehat{\mu}((A^{T})^{-k}\lambda)|e_{\lambda }:\lambda\in\Lambda_{k}\}$ is a weighted Fourier Parseval frame for
$L^2(\mu_k)$, completing the proof of (ii).
\eproof

\bigskip
Theorem \ref{complete1} has the following immediate
consequence, which will be used in the subsequent
analysis of the digit sets.

\bigskip
\begin{coro}\label{prop-finite-level-completeness}
Under the assumptions of Theorem \ref{complete1},
for every $k\ge1$,
\begin{equation}\label{eq-finite-level-completeness}
\operatorname{span}\left\{e_{\lambda}:
\lambda\in\Lambda\cap(\mathcal{Z}(\widehat{\mu}_k)\cup\{0\})\right\}=L^2(\mu_k).
\end{equation}
\end{coro}
\begin{proof}
By Theorem \ref{complete1} (ii), the set $\{e_{\lambda}: \lambda\in\Lambda_k\}$ spans $L^2(\mu_k)$, since
all the corresponding weights are nonzero and $L^2(\mu_k)$ has finite dimension. Theorem \ref{complete1} (i) shows that $\Lambda_k\subset\mathcal{Z}(\widehat{\mu}_k)\cup\{0\}.$ This proves the result.
\end{proof}

\bigskip

\section{The {\L}aba-Wang conjecture under (FLZ)}

Throughout this section, we work in dimension one with $0<\rho<1$, $0\in\D\subset\R$ and $m=\#\D\geq2$.  In this setting, the corresponding self-similar measure is written as $\mu=\mu_{\rho,\D}$. We retain the notation of Sections 1 and 2. Specializing the convolution
formula to $A=[\rho^{-1}]$ gives 
\begin{equation}\label{eq-section-product}
\widehat\mu_{\rho,\D}(\xi)=\prod_{j=1}^{\infty}M_{\D}(\rho^j\xi),
\qquad
\mathcal Z(\widehat\mu_{\rho,\D})=\bigcup_{j=1}^{\infty}\rho^{-j}\mathcal Z(M_{\D}).
\end{equation}
Likewise,
$${\mathcal Z}(\widehat{\mu}_{k})=\bigcup_{j=1}^k\rho^{-j}{\mathcal Z}(M_{\D}).$$
Recall that $\D$ satisfies the finite-lattice-zero condition (FLZ): there exist finitely many nonzero real numbers $\alpha_1, \alpha_2, \cdots, \alpha_N$ such that 
$${\mathcal Z}(M_{\D})\subset\bigcup_{k=1}^N\alpha_k\Z.$$

\subsection{Contraction ratios with no rational power.} In this subsection, we show that if $\rho^r\not\in\Q$ for every integer $r\geq1$, then $\mu_{\rho, \D}$ cannot admit a spectrum. We start with a simple observation.

\bigskip

\begin{lem}\label{lem-nu}
Suppose that $\rho^r\not\in\Q$ for every integer $r\geq1$ and $\D\subset\R$ is a finite set satisfying (FLZ). Then for any orthogonal set $\Lambda$ of $\mu_{\rho, \D}$ and any  $\beta\neq0$,
$$\#(\Lambda\cap \beta\Z)\le m^N.$$
\end{lem}
\begin{proof} Let $\Gamma=\Lambda\cap\beta\Z$ and $\Z_0$ denote the set of nonzero integers. 
 The orthogonality of $\Lambda$ and the (FLZ) assumption implies that 
$$(\Gamma-\Gamma)\setminus\{0\}\subset {\mathcal Z}(\widehat{\mu}_{\rho,\D})\subset \bigcup_{j=1}^{\infty}\bigcup_{l=1}^N\rho^{-j}\alpha_l\Z_0.$$
We claim that for each fixed $1\le l\le N$, $\Gamma-\Gamma$ intersects at most one of $\rho^{-j}\alpha_l\Z_0, j\geq1$. Indeed, if distinct indices $j_1, j_2$ occurred, there would be nonzero integers  $u_1, u_2, v_1, v_2$ with
 $$
\beta u_i=\rho^{-j_i}\alpha_lv_i,\qquad i=1,2.
$$
Dividing the two equalities would give
$$
\rho^{j_1-j_2}=\frac{v_1u_2}{v_2u_1}\in\Q,
$$
contrary to the assumption.

For each $l$, choose the unique index $j_l$ if one exists, and set $j_l=1$ otherwise. Since every nonzero difference of two elements of $\Gamma$ is a zero of $\widehat\mu$, we obtain
$$
(\Gamma-\Gamma)\setminus\{0\}
\subset\bigcup_{l=1}^N\rho^{-j_l}\mathcal Z(M_{\D}).
$$
Consider the finite convolution measure
$$
\nu:=\delta_{\rho^{j_1}\D}*\cdots*\delta_{\rho^{j_N}\D}.
$$
Its Fourier-transform zero set contains the union on the right. Hence $\Gamma$ is an orthogonal set for $L^2(\nu)$, and therefore
\[
\#\Gamma\leq\dim L^2(\nu)
=\#\operatorname{supp}\nu\leq m^N.
\qedhere
\]
\end{proof}

\bigskip
\begin{theo}\label{irrational}
Suppose that (FLZ) holds. Then $\rho^r\not\in\Q$ for every integer $r\geq1$ implies that $\mu_{\rho,\D}$ is not a spectral measure.
\end{theo}
\begin{proof} Suppose, to the contrary, that $\mu_{\rho,\D}$ has a spectrum $\Lambda$ with $0\in\Lambda$. For every $k\geq1$, put
$$
\Lambda_{k}
=\{\lambda\in\Lambda:\widehat\mu(\rho^{k}\lambda)\neq0\}.
$$
By Theorem \ref{complete1},
\begin{equation}\label{eq-section-level-zeros}
\Lambda_{k}
\subset\{0\}\cup\mathcal Z(\widehat\mu_k)
\subset\bigcup_{j=1}^k\bigcup_{l=1}^N\rho^{-j}a_l\Z,
\end{equation}
and the associated weighted exponential family is a Parseval frame for $L^2(\mu_k)$. Consequently,
\begin{equation}\label{eq-Lambda}
\#\Lambda_{k}\geq\dim L^2(\mu_k)=m^k.
\end{equation}
Applying Lemma \ref{lem-nu} to the orthogonal set $\Lambda$ in $L^{2}(\mu_{\rho,\D})$ and each lattice set $\rho^{-j}\alpha_l\Z$,  we have
$$\#\Lambda_{k}\le \sum_{j=1}^k\sum_{l=1}^N \#(\Lambda\cap \rho^{-j}\alpha_l\Z )\le k\cdot Nm^N.$$
Together with \eqref{eq-Lambda}, this gives
$$m^k\le k\cdot Nm^N\quad \text{for all }k\geq1.$$
This is impossible since $m\geq2$ and $N$ is constant. Thus, $\mu_{\rho,\D}$ is not a spectral measure.
\end{proof}

\bigskip
\subsection{Spectra in a single rational direction} 
We now consider the case $\rho^r\in\Q$ for some integer $r\geq1$. Recall that in dimension one, the
iterated digit set is
\begin{equation}\label{eq-section-digit}
\D_k=\D+\rho^{-1}\D+\cdots+\rho^{1-k}\D.
\end{equation}
By Theorem \ref{DC2021} and Lemma \ref{wov} (iii), if $\mu$ is  spectral, then $\#\D_k=m^k$ and $\mu_k=\delta_{\rho^k\D_k}$.  Consequently, regrouping the convolution $\mu_{\rho,\D}=\mu_{\rho^r, \D_r}.$ 

\bigskip
\begin{lem}\label{lem-finite-lattice}
Suppose that $\mu_{\rho,\D}$ is a spectral measure and that $\D$ satisfies (FLZ). Then $\D_r$ also satisfies (FLZ).
\end{lem}

\begin{proof}
By assumption, there exist nonzero real
numbers $\alpha_1,\ldots,\alpha_N$ such that
$$
\mathcal Z(M_{\D})
\subset\bigcup_{k=1}^{N}\alpha_k\Z.
$$
By Lemma \ref{wov}, the expansions in $\D_r$ are distinct. Hence
\begin{equation*}
M_{\D_r}(\xi)=\prod_{j=0}^{r-1}M_{\D}(\rho^{-j}\xi).
\end{equation*}
It follows that
\begin{equation}\label{eq-iterated-zero-set}
\mathcal Z(M_{\D_r})
=\bigcup_{j=0}^{r-1}
\rho^{j}\mathcal Z(M_{\D})\subset
\bigcup_{j=0}^{r-1}
\bigcup_{k=1}^{N}
\rho^{j}\alpha_k\Z.
\end{equation}
Since the union on the right consists of
finitely many lattices, the conclusion
follows.
\end{proof}

\bigskip
Lattices whose generators have rational ratios can be placed in a common lattice by clearing
the finitely many denominators. Regroup the lattices in \eqref{eq-iterated-zero-set} in this way, and relabel their
generators and their number for this subsection. We may therefore write
\begin{equation}\label{eq-FLZ}
{\mathcal Z}(M_{\D_r})=\bigcup_{\ell=1}^KZ_{\ell},\quad \text{where }Z_{\ell}={\mathcal Z}(M_{\D_r})\cap\beta_{\ell}\Z,\quad  \frac{\beta_\ell}{\beta_k}\notin\Q.
\ (\ell\neq k)
\end{equation} 
In particular, the additive subgroups
$\beta_\ell\Q$ intersect pairwise only at $0$. Proposition \ref{prop-lattice} below shows that any spectrum of $\mu$  must lie in a single $\beta_\ell\Q$.  The proof requires a version of infinite Ramsey theorem about coloring of graphs,  which was first introduced by the first-named author and others \cite{AHL2023} to study the spectral problem of fractal measures. One can refer to \cite[Theorem A]{R1929} for details. 

\bigskip
\begin{theo}\label{theo-Ramsey}[Infinite Ramsey Theorem] 
 Let $\A$ be a countable infinite set and let $\A^{(k)}$ be the set of all $k$ elements subsets of $\A.$ For any splitting of $\A(k)$ into $N$ classes, there exists an infinite subset $\A_0\subseteq\A$ such that $\A_0(k)$ is contained in the same class.
\end{theo}

\bigskip

\begin{prop}\label{prop-lattice}
Suppose that $\rho^r\in\Q$  and $\D_r$ satisfies \eqref{eq-FLZ}. Then every spectrum $\Lambda$  of  $\mu$ with $0\in\Lambda$ satisfies 
\begin{equation}\label{eq-AW}
\Lambda\subset\beta_{\ell_0}\Q
 \end{equation}
 for some $1\le\ell_0\le K$.
\end{prop}
\begin{proof}
Since $\Lambda$ is an orthogonal set, we have 
\begin{equation*}
(\Lambda-\Lambda)\setminus\{0\}\subset{\mathcal Z}(\widehat{\mu})=\bigcup_{n=1}^{\infty}\rho^{-rn}{\mathcal Z}(M_{\D_r})=\bigcup_{\ell=1}^K\bigcup_{n=1}^{\infty}\rho^{-rn}Z_{\ell}\subset\bigcup_{\ell=1}^K\beta_\ell\Q.
\end{equation*}
We partition all subsets of $\Lambda(2)$  into $K$ classes:
 $$
{\mathcal S}_\ell=\left\{\{\lambda_1, \lambda_2\}\subset\Lambda: \lambda_1-\lambda_2\in \beta_\ell\Q\right\}, \quad \ell= 1,2,...,K.
$$
 By the infinite Ramsey theorem, there is an  infinite subset $\Lambda_0$ of $\Lambda$ such that $\Lambda_0(2)$ are in the same class, say ${\mathcal S}_{\ell_0}$. It means that 
 \begin{equation}\label{eq-lattice1}
 \Lambda_0-\Lambda_0\subset \beta_{\ell_0}\Q.    
 \end{equation}

Fix $\lambda_*\in\Lambda_0$. It follows that
$$
\Lambda_0\subset\lambda_*+\beta_{\ell_0}\Q.
$$
Now let $\lambda\in\Lambda$ be arbitrary. For each $\lambda'\in\Lambda_0\setminus\{\lambda\}$, the difference $\lambda-\lambda'$ belongs to one of the finitely many groups $\beta_{1}\Q,\ldots,\beta_{K}\Q$. Hence there are distinct $\lambda_1,\lambda_2\in\Lambda_0$ and some $\ell$ such that
$$
\lambda-\lambda_1,\quad  \lambda-\lambda_2\in \beta_{\ell}\Q.
$$
Subtracting these differences yields
$$
0\neq\lambda_2-\lambda_1\in \beta_{\ell}\Q\cap \beta_{\ell_0}\Q.
$$
Since distinct $\beta_{\ell}$ and $\beta_{\ell_0}$ are rationally incommensurable, so the groups are pairwise disjoint away from $0$. This forces $\ell=\ell_0$. Thus $\lambda-\lambda_1\in \beta_{\ell_0}\Q$ and $\lambda_1-\lambda_*\in \beta_{\ell_0}\Q$, giving
$$
\lambda\in\lambda_*+\beta_{\ell_0}\Q.
$$
We have proved that $\Lambda\subset\lambda_*+\beta_{\ell_0}\Q$. Since $0\in\Lambda$, the coset is $\beta_{\ell_0}\Q$ itself, proving \eqref{eq-AW}.
 \end{proof}

\bigskip

\subsection{From rational spectra to lattice digit sets} We next pass from the structure of a spectrum to that of the digit set. This is the
central step of the proof. No (FLZ) assumption is needed in this result.

Let $E\subset\R$ be a finite nonempty set. Following Lagarias and Wang \cite{LW1996}, define an equivalence relation on $E$ by 
\[a\sim a'\quad\Longleftrightarrow\quad a-a'\in\Q.\]
 This relation $\sim$ induces a partition of $E$ into nonempty equivalence classes, call it $E=\bigcup_{k=1}^KE_k.$
Define the {\it common rational zero set} and the {\it exceptional rational zero set} by
$$
X_E=\{\xi\in\Q:M_{E_k}(\xi)=0\text{ for every }1\leq k\leq K\},\quad  Y_E=(\mathcal Z(M_E)\cap\Q)\setminus X_E.
$$
Here $X_E\subset\mathcal Z(M_E)$ because
$$
M_E(\xi)=\sum_{k=1}^K\frac{\#E_k}{\#E}M_{E_k}(\xi).
$$

\bigskip

\begin{prop}\label{rational-zeros}
With the above notation, there exist a positive integer $L$ and finitely many rational numbers $t_1,\ldots,t_h$ such that
\begin{equation}\label{eq-common-rational-zeros}
X_E=\bigcup_{i=1}^h(t_i+L\Z),
\end{equation}
where the union is understood to be empty when $X_E=\emptyset$. Moreover, $Y_E$ is finite. 
\end{prop}

\begin{proof}
Since the differences between any two elements
of the same equivalence class are rational,
there exists a positive integer $L$ such that
$$
L(a-a')\in\Z
\quad
\text{whenever}\,\,a,a'\in E_k
\text{ for some }k.
$$
Fix $a_k\in E_k$. Then
$$
M_{E_k}(\xi+L)
=e^{-2\pi i La_k}M_{E_k}(\xi).
$$
Thus, $X_E+L=X_E$.  Since each $M_{E_k}$ is a nonzero exponential
polynomial, it has only finitely many zeros
in a compact interval. Consequently, $X_E\cap[0, L)$ is finite. Writing
\[
X_E\cap[0,L)=\{t_1,\ldots,t_h\}\subset\mathbb{Q},
\] and then \eqref{eq-common-rational-zeros} follows.

\medskip
Next, we prove that $Y_E$ is finite. Fix $\xi\in Y_{E}$, we have
\begin{equation*}
\sum_{a\in E}e^{-2\pi i a\xi}=0.
\end{equation*}
We may partition $E$ into nonempty subsets
$S_1,\ldots,S_t$ such that
$$
\sum_{a\in S_j}e^{-2\pi i a\xi}=0,
\quad 1\le j\le t,
$$
and each of these zero sums is minimal,
in the sense that no proper nonempty
subsum vanishes. 
Since $\xi\notin X_{E}$, at least one of
the sets $S_j$ contains two elements
whose difference is irrational.
Indeed, otherwise every $S_j$ would
be contained in one of the equivalence
classes $E_k$, which would imply
$$
M_{E_k}(\xi)=0
\quad\text{for all }1\le k\le K,
$$
contradicting $\xi\notin X_E$. 
Fix such a minimal zero-sum subset
$$
S=\{a_0,a_1,\ldots,a_{\ell}\}
\subset E,
$$
where at least one of the differences
$a_j-a_0$ is irrational.
For any rational number $\xi$ for which
$S$ is a minimal zero-sum subset, we have
\begin{equation}\label{eq-ESS-rational}
-\sum_{j=1}^{\ell}
e^{-2\pi i(a_j-a_0)\xi}=1.
\end{equation}
Moreover, this solution is nondegenerate
because the original zero sum is minimal.

Consider the multiplicative subgroup
$$
\Gamma_S=\left\{v_q=\left(e^{-2\pi i(a_1-a_0)q},e^{-2\pi i(a_2-a_0)q},\cdots,e^{-2\pi i(a_{\ell}-a_0)q}\right):q\in\Q\right\}\subset(\C^\times)^\ell.
$$
This group has rank at most one. Indeed, for every $q=p/t\in\Q$ with $p\in\Z$ and $t\in\Z^+$, the $t$-th power of the corresponding
element of $\Gamma_S$ equals the $p$-th power of the element
corresponding to $q=1$. By the theorem of Evertse, Schlickewei
and Schmidt \cite{ESS2002}, equation
\eqref{eq-ESS-rational} has only finitely
many nondegenerate solutions in $\Gamma_S$. Furthermore, $v_{q_1}\neq v_{q_2}$ whenever $q_1\neq q_2\in\Q$. Indeed, if two
rational numbers $q_1,q_2$ have the
same vector $v_{q_1}= v_{q_2}$, then
$$
(a_j-a_0)(q_1-q_2)\in\Z
\quad(1\le j\le\ell).
$$
Since at least one difference
$a_j-a_0$ is irrational, this forces
$q_1=q_2$.
Thus, for each fixed mixed minimal
zero-sum set $S$, there are only
finitely many rational numbers $\xi$
satisfying \eqref{eq-ESS-rational}
nondegenerately. 
Since $E$ has only finitely many
subsets, we conclude that
$Y_E$ is finite.
\end{proof}

\bigskip
The next theorem turns the rationality of a spectrum into a corresponding rationality
statement for an iterated digit set. Its proof is the point at which the completeness of weighted
Fourier Parseval frames is essential.
 \bigskip

 \begin{theo}\label{th-lattice-spectrum}
Suppose that $\rho^r\in\Q$ for some integer $r\geq1$ and that $\mu_{\rho,\D}$ admits a spectrum $\Lambda\subset\beta\Q$ for some $\beta\neq0$. Then $\beta\D_{r}\subset\Q$. 
\end{theo}

\begin{proof} Note that $\Lambda$ is a spectrum of $\mu_{\rho, \D}$ if and only if $\beta^{-1}{\Lambda}-a$ is a spectrum of $\mu_{\rho, \beta\D}$ for all $a\in\R$. It suffices
first to consider the case $\beta=1$ and $0\in\Lambda$.

Suppose, to the contrary, that $\D_r\not\subset\Q$. Since $0\in\D_r$, its rational equivalence partition
$$
\D_r=\bigcup_{k=1}^KE_k
$$
contains at least two classes, so $K\geq2$. Apply Proposition \ref{rational-zeros} to $E=\D_r$, and abbreviate $X=X_{\D_r}$ and $Y=Y_{\D_r}$. In particular, $Y$ is finite. Choose $s\geq1$ sufficiently large that
\begin{equation}\label{eq-dimension-inequality}
1+s\#Y<K^s,
\end{equation}
and let $Y_s=\bigcup_{j=1}^s \rho^{-jr}Y$. Then $\#Y_s\leq s\#Y$.

Write 
$\Sigma_K^s=\{1, 2, \cdots, K\}^s.$
For every $I=i_1i_2\cdots i_s\in\Sigma_K^s$, define 
$$E_{I}=\rho^r E_{i_1}+\rho^{2r}E_{i_2}+\cdots+\rho^{sr}E_{i_s}$$
which is a subset of $\rho^{sr}{\D}_{sr}$. By Lemma \ref{wov}, all expansions in $\rho^{sr}\D_{sr}$ are distinct. In particular,
the sets $E_I$, $I\in\Sigma_K^s$, are
pairwise disjoint, and
\begin{equation}\label{eq-EI-card}
\#E_I=\prod_{j=1}^{s}\#E_{i_j}, \quad
M_{E_I}(\xi)=\prod_{j=1}^sM_{E_{i_j}}(\rho^{jr}\xi).
\end{equation} 
Consider the homogeneous system
\begin{equation}\label{eq-linear-system}
\begin{cases}
\displaystyle
\sum_{I\in\Sigma_K^s}
c_I M_{E_I}(y)=0,
& y\in Y_s,\\[6pt]
\displaystyle
\sum_{I\in\Sigma_K^s}c_I=0.
\end{cases}
\end{equation}
Since the number of unknowns is $K^s$,
whereas the number of equations is at
most $1+s\#Y<K^s$, the system admits
a nonzero solution
$$
(c_I)_{I\in\Sigma_K^s}
\in\C^{K^s}\setminus\{0\}.
$$
Define a function on the support of $\mu_{rs}$ by
\begin{equation*}\label{eq-f-construction}
f(x)=
\sum_{I\in\Sigma_K^s}
\frac{m^{rs} c_I}{\#E_I}
{\mathcal X}_{E_I}(x).
\end{equation*}
Since the sets $E_I$ are pairwise
disjoint and the coefficients $c_I$
are not all zero, we have
$f\neq0$ in $L^2(\mu_{rs}).$
Also, each atom of $\mu_{rs}$ has mass $m^{-rs}$ (by Lemma \ref{wov} (iii)). Thus,
\begin{equation}\label{eq-f-fourier}
\begin{aligned}
\langle f,e_\lambda\rangle_{L^2(\mu_{rs})}
&=
\sum_{I\in\Sigma_K^s}
\frac{m^{rs} c_I}{\#E_I}
\int_{E_I}e_{\lambda}(-x)
\,d\mu_{rs}(x)\\
&=
\sum_{I\in\Sigma_K^s}
c_I M_{E_I}(\lambda), \quad \lambda\in\R.
\end{aligned}
\end{equation}
In particular, by \eqref{eq-linear-system},
\begin{equation}\label{eq-f-zero-Y}
\langle f,e_\lambda\rangle_{L^2(\mu_{rs})}
=0
\quad
\text{for all }\lambda\in Y_s\cup\{0\}.
\end{equation}

\bigskip
On the other hand, Theorem \ref{complete1} applied at level $rs$ and the equality $\mu_{\rho,\D}=\mu_{\rho^r,\D_r}$ give
\begin{equation}\label{eq-level-rational-zeros}
\begin{aligned}
\Lambda_{rs}\setminus\{0\}
&\subset\left(\bigcup_{j=1}^s\rho^{-jr}\mathcal Z(M_{\D_r})\right)\cap\Q\\
&=\bigcup_{j=1}^s\rho^{-jr}(X\cup Y)
=\left(\bigcup_{j=1}^s\rho^{-jr}X\right)\cup Y_s.
\end{aligned}
\end{equation}
Here we used the assumption $\rho^r\in\Q$, which implies
that $\rho^{-jr}\in\Q\setminus\{0\}$ for every $j\geq1$.
We now show that
\begin{equation}\label{eq-all-orthogonal}
\langle f,e_\lambda\rangle_{L^2(\mu_{rs})}
=0
\qquad
\text{for every }\lambda\in\Lambda_{rs}.
\end{equation}
Indeed, the assertion follows from
\eqref{eq-f-zero-Y} if
$\lambda\in Y_s\cup\{0\}$.
Otherwise, 
there exists $1\leq j\leq s$ such that
$$
\lambda\in \rho^{-jr}X.
$$
Thus $\rho^{jr}\lambda\in X$, and by the definition of $X$, 
$$
M_{E_k}(\rho^{rj}\lambda)=0
\qquad
\text{for all }1\leq k\leq K.
$$
Therefore, for every
$I=i_1\cdots i_s\in\Sigma_K^s$,
\begin{equation*}
\begin{aligned}
M_{E_I}(\lambda)
=\prod_{j=1}^{s}
M_{E_{i_j}}(\rho^{jr}\lambda)=0.
\end{aligned}
\end{equation*}
It follows from \eqref{eq-f-fourier}
that
$\langle f,e_\lambda\rangle_{L^2(\mu_{rs})}=0.$
This proves \eqref{eq-all-orthogonal}. But Theorem \ref{complete1} says that
$$
\big\{|\widehat\mu_{>rs}(\lambda)|e_\lambda:\lambda\in\Lambda_{rs}\big\}
$$
is a weighted Fourier Parseval frame for $L^2(\mu_{rs})$. Therefore
$$
\|f\|_{L^2(\mu_{rs})}^2
=\sum_{\lambda\in\Lambda_{rs}}
|\widehat\mu_{>rs}(\lambda)|^2
|\langle f,e_\lambda\rangle_{L^2(\mu_{rs})}|^2=0,
$$
contradicting $f\neq0$. Hence $\D_r\subset\Q$.
\end{proof}

\bigskip
We finish with a simple lemma that converts finitely many lattice directions into a single
rational lattice when the digits are integers.
\bigskip

\begin{lem}\label{lem-finite-lattice}
Let $E\subset\Z$ ba a
finite digit set satisfying  (FLZ), then there is an integer $\kappa\geq1$ such that 
$${\mathcal Z(M_{E})}\subset\frac1{\kappa}\Z.$$
\end{lem}
\begin{proof}
The function $M_{E}$ is $1$-periodic, nonzero and real analytic. Hence it has finitely many zeros modulo $\Z$. Let $\xi$ be any such zero. The infinite set $\xi+\Z$ is contained in a finite union $\bigcup_{\ell=1}^N\alpha_{\ell}\Z$. Therefore, two distinct members in $\xi+\Z$ belong to the same $a_{\ell}\Z$. Their difference shows that $a_{\ell}\in\Q$, and then $\xi\in\Q$. Thus all the zeros of $M_E$ modulo $\Z$ are rational. Taking $\kappa$ to be a common denominator proves the assertion. 
\end{proof}

\bigskip
Finally,  we can prove our second main theorem.

\bigskip

{\bf Proof of Theorem \ref{main-theorem}}. 
Suppose that $\mu_{\rho,\D}$ is a spectral measure and fix a spectrum $\Lambda$ with $0\in\Lambda$.
Theorem \ref{irrational} implies that $\rho^r\in\Q$ for some $r\geq1$ and  
Proposition \ref{prop-lattice} yields a nonzero real number $\beta_0$ such that 
$$ \Lambda\subset\beta_0\Q.$$ 
Theorem \ref{th-lattice-spectrum} therefore implies
\begin{equation}\label{eq-main-rational-digits}
\beta_0\D_r\subset\Q.
\end{equation}
Because $0\in\D$, both $\D$ and $\rho^{-1}\D$ are contained in $\D_r$ when $r\geq2$. Choose $d\in\D\setminus\{0\}$. By \eqref{eq-main-rational-digits}, $\beta_0d\in\Q\setminus\{0\}$ and $\beta_0\rho^{-1}d\in\Q.$
It follows that $\rho^{-1}\in\Q$. For $r=1$, this is immediate from $\rho=\rho^r$ and  $\D=\D_r$. Thus, in all cases
$$
\rho\in\Q,\quad \beta_0\D\subset\Q.
$$
Since $\D$ is finite, choose a positive integer $M$ such that $\alpha:=M\beta_0$ satisfies $\alpha\D\subset\Z$.  This proves (ii).

Now, the integer digit set $\alpha\D\subset\Z$ satisfies (FLZ), Lemma \ref{lem-finite-lattice}
implies that there exists an integer
$\kappa\ge1$ such that
$$
\mathcal Z(M_{\alpha\D})
\subset\frac1{\kappa}\Z.
$$
According to \cite[Theorem 1.3]{AW2021}, we conclude that
$\rho^{-1}$ is an integer. This proves (i).

Finally, $\alpha^{-1}\Lambda$ is a spectrum of $\mu_{\rho,\alpha\D}$. The orthogonality of $\alpha^{-1}\Lambda$ implies that
$$
\alpha^{-1}\Lambda\setminus\{0\}
\subset
\mathcal Z(\widehat{\mu}_{\rho,\alpha\D})=\bigcup_{k=1}^{\infty}\rho^{-k}{\mathcal Z}(M_{\alpha\D})\subset \frac1{\kappa}\Z.
$$
Consequently,
$$
\Lambda=\alpha\cdot\alpha^{-1}\Lambda
\subset\frac{\alpha}{\kappa}\Z.
$$
This completes the proof.
\eproof

\bigskip
\section{Examples and remarks}

In this section, we present two examples to illustrate our Theorem \ref{complete1}. 
They illustrate different ways
in which the spectrality of the infinite convolution
is inherited by its finite convolution factors.
\bigskip

\begin{example}
Let $A=[4]$ and $\D=\{0,2\}$. The corresponding
self-similar measure $\mu$ is the well-known
middle-fourth Cantor spectral measure. As mentioned in the introduction,  it admits a spectrum 
\[
\Lambda=
\left\{
\sum_{j=0}^{k-1}4^j\ell_j:
k\geq 1,\,\,
\ell_j\in\{0,1\}
\right\}.
\]
For every $k\geq1$, let $L_k=\sum_{j=0}^{k-1}4^j\{0,1\}.$
Since
$$
\mathcal Z(\widehat\mu)
=\bigcup_{j=0}^{\infty}4^j(2\Z+1)
$$
and $\Lambda=L_k\oplus4^k\Lambda$, we have
\begin{eqnarray*}
\Lambda_k
&=&\left\{\,\lambda\in\Lambda:
\widehat\mu(4^{-k}\lambda)\neq0\,\right\}\\
&=&\{0\}\cup
\left((L_k\setminus\{0\})\oplus4^k\Lambda\right)\\
&\equiv&L_k\pmod{4^k}.
\end{eqnarray*}
Since $\mu_k=\delta_{4^{-k}\D_k}$ and $\D_k\subset\Z$,
it follows that 
$$
\left\{\,e_\lambda|_{4^{-k}\D_k}:
\lambda\in\Lambda_k\,\right\}
=
\left\{\,e_\lambda|_{4^{-k}\D_k}:
\lambda\in L_k\,\right\}.
$$
As $(4,\D,\{0,1\})$ is a Hadamard triple,
the latter set forms an orthonormal basis for
$L^2(\mu_k)$ for every $k\geq1$.
\end{example}

\bigskip
In the preceding example, the exponential family
induced by Theorem~\ref{complete1} reduces to an
orthonormal basis after identifying coincident
exponentials. The following example shows that
this need not be the case.

\bigskip
\begin{example} We revisit a classical example of Lagarias and Wang
\cite[Example 3.1]{LW1996-2}, which was subsequently considered by An and Lai \cite[Example 1.3]{AL2023}.
Let $A=[4]$ and 
$$\D=\{0,1,8,9\}=\{0, 1\}\oplus\{0, 8\}.$$
Then the corresponding self-similar measure $\mu$ is the normalized  Lebesgue measure supported on $T=[0, 1]\cup[2, 3]$. It
is also well-known that $\mu$ is spectral with a spectrum $\Lambda=\{0, \frac14\}+\Z$. For each $k\geq1$,  
\begin{eqnarray*}
\Lambda_k
&=&\{\lambda\in\Lambda:
\widehat\mu(4^{-k}\lambda)\neq0\}\\
&=&\{0\}\cup\left(\Z+\frac14\right)\cup
\left(\Z\setminus
\left(4^k\Z\cup4^{k-1}(2\Z+1)\right)\right)
.
\end{eqnarray*}
In this case,
$$
\#\left\{\,e_\lambda|_{4^{-k}\D_k}:
\lambda\in\Lambda_k\,\right\}
=2\cdot4^k-2>4^k.
$$
Thus, even after identifying coincident exponentials,
the exponential family induced by Theorem \ref{complete1} is redundant. Nevertheless, it contains an exponential orthonormal basis. Indeed,
$$
L_k:=\sum_{j=0}^{k-1}4^j
\left\{0,2,\frac14,\frac94\right\}\subset\Lambda_k,
$$
and $E(L_k)$ is an orthonormal basis for $L^2(\mu_k)$. 
\end{example}
\bigskip

In view of these examples and the question posed in the
introduction, we conclude this paper with the following
conjecture which
seems to be a reasonable description of the equivalent of spectrality of self-similar measure $\mu_{A, \D}$ and $\mu_k$ ($k\geq1$).

\bigskip
\begin{conj}
Let $A\geq 2$ be an integer and $\D\subset\Z$ be a finite set. Then $\mu_{A,\D}$ is spectral if and only if $\mu_k$ is spectral for every $k\ge 1$.   
\end{conj}

\end{document}